\documentclass[12pt,letterpaper,leqno]{amsart}
\usepackage[utf8]{inputenc}
\usepackage{amsmath,amssymb,amsthm,mathtools}
\usepackage{booktabs,needspace,tikz}
\usetikzlibrary{arrows.meta}

\usepackage[colorlinks=true,linkcolor=blue,citecolor=blue,urlcolor=black]{hyperref}
\hypersetup{pdfauthor={Qingtao Chen and Shengmao Zhu},pdftitle={Turaev-Viro invariants, colored Jones polynomials, and volume for nonorientable 3-manifolds},
pdfsubject={Quantum topology and hyperbolic geometry},
pdfkeywords={Turaev-Viro invariant, colored Jones polynomial, orientation cover, Gieseking manifold, N21}}
\ifdefined\pdfinfoomitdate\pdfinfoomitdate=1\fi
\ifdefined\pdfsuppressptexinfo\pdfsuppressptexinfo=15\fi
\newtheorem{theorem}{Theorem}[section]
\newtheorem{proposition}[theorem]{Proposition}
\newtheorem{lemma}[theorem]{Lemma}
\newtheorem{corollary}[theorem]{Corollary}
\theoremstyle{remark}

\numberwithin{equation}{section}
\numberwithin{figure}{section}
\numberwithin{table}{section}
\newcommand{\TV}{\operatorname{TV}}
\newcommand{\Vol}{\operatorname{Vol}}
\newcommand{\MT}{\operatorname{MT}}
\newcommand{\Tet}{\operatorname{Tet}}
\newcommand{\ii}{\mathrm i}
\newcommand{\R}{\mathbb R}
\newcommand{\Q}{\mathbb Q}
\newcommand{\Z}{\mathbb Z}
\newcommand{\F}{\mathbb F_2}
\newcommand{\I}{\mathcal I_r}
\newcommand{\N}{N_{2_1}}
\newcommand{\Cat}{\mathsf C}
\newcommand{\J}{\mathcal J}
\newcommand{\JF}{J^{\mathrm{fr}}}
\newcommand{\JR}{J^{\mathrm{red}}}
\newcommand{\qbin}[2]{\genfrac{[}{]}{0pt}{}{#1}{#2}}
\newcommand{\doi}[1]{\href{https://doi.org/#1}{\textup{doi:}\nolinkurl{#1}}}
\newcommand{\arxiv}[1]{\href{https://arxiv.org/abs/#1}{\textup{arXiv:}\nolinkurl{#1}}}

\begin{document}
\title[Volume conjecture for the Turaev-Viro invariants]%
{Volume conjecture for the Turaev-Viro invariants of certain nonorientable \(3\)-manifolds}
\author{Qingtao Chen}
\address{Department of Applied Mathematics, Xi'an Jiaotong-Liverpool University,\newline
Suzhou, Jiangsu, 215123, China}
\email{\href{mailto:Qingtao.Chen@xjtlu.edu.cn}{Qingtao.Chen@xjtlu.edu.cn}}
\author{Shengmao Zhu}
\address{Department of Mathematics, Zhejiang Normal University,\newline
Jinhua, Zhejiang, 321004, China}
\email{\href{mailto:szhu@zju.edu.cn}{szhu@zju.edu.cn}}
\date{}
\begin{abstract}
We express the odd-level Turaev--Viro invariant of a compact
nonorientable \(3\)-manifold as a sum of framed colored Jones evaluations.
We apply the formula to the Gieseking manifold and to \(N_{2_1}\).
Finally we prove asymptotics of their Turaev--Viro invariants leading to the volume conjecture in both cases.
\end{abstract}
\maketitle

\begingroup
\linespread{0.93}\selectfont
\tableofcontents
\par\removelastskip
\endgroup
\clearpage

\section{Introduction}

In \cite[Conjecture~1.1]{CY}, the first author and Yang proposed
the volume conjecture for Turaev--Viro invariants. It predicts that
the exponential growth rate at \(q=e^{2\pi\ii/r}\) recovers hyperbolic
volume as \(r\) tends to infinity through odd integers. Their
numerical examples include two nonorientable cusped manifolds,
the Gieseking manifold \(G\) and the two-tetrahedron manifold
\(\N\) \cite[\S3.4]{CY}. In each case the state sum has at most
two independent labels, yet its terms undergo substantial cancellation.

The contribution of a tetrahedron to the state sum is a quantum
\(6j\)-symbol. For a class of hyperbolic tetrahedra, the first
author and Murakami \cite{CM} expressed the leading coefficient
in the asymptotics of this symbol in terms of the Gram determinant.
Belletti, Detcherry, Kalfagianni and Yang \cite{BDKY} used sharp
bounds on the growth of quantum \(6j\)-symbols to prove the volume
conjecture for fundamental shadow link complements.

For link exteriors in \(S^3\), Detcherry, Kalfagianni and Yang
\cite[Theorem~1.1]{DKY} expressed the Turaev--Viro invariant as a
sum of squared moduli of colored Jones evaluations. They used this
formula to prove the volume conjecture for the exteriors of the
figure-eight knot and the Borromean rings. For the figure-eight
knot, Wong and Au \cite{WA} studied the dependence of the colored
Jones polynomial on the color and obtained the leading asymptotics
of the Turaev--Viro invariant of the knot exterior.

Wong and Yang \cite{WYFill} proved the volume conjecture for both
the Reshetikhin--Turaev and the Turaev--Viro invariants of every
closed hyperbolic Dehn filling of the figure-eight knot exterior.
They also proposed a relative version of the conjecture for a
colored framed link in a closed oriented \(3\)-manifold
\cite[Conjecture~1.1]{WYRel}. It relates the asymptotics of the
relative Reshetikhin--Turaev invariant to the volume and the
Chern--Simons invariant of a hyperbolic cone metric with singular
locus the link. The limiting color ratios determine the cone angles.

In \cite[\S3]{CZ} we adapted Wong and Yang's method for rational
surgery \cite{WYFill} to compute the relative invariant of the
knot left after filling one cusp of the Whitehead link exterior.
Summing the squared moduli of these invariants over the color of
the knot gave the leading asymptotics of the Turaev--Viro invariant
for a range of filling slopes \cite[Eq.~(1.11) and Theorem~1.5]{CZ}.

For a nonorientable manifold the orientation cover is connected.
At a Klein bottle cusp we pair a single torus state with the state
of an interval bundle. When this is the only cusp, the knot in the
relative invariant is the core of a Dehn filling of the orientation
cover. The resulting sum is linear in the colored knot evaluations,
so cancellation between colors can affect the leading term.
We derive the pairing formula and analyze this cancellation for
\(G\) and \(\N\).

\subsection{A colored Jones formula}
Throughout the paper set
\[
 r=2m+1\ge3,\qquad A=e^{\pi\ii/r},\qquad q=A^2,\qquad
 \theta=2\pi/r,\qquad
 [n]=\frac{\sin(n\theta)}{\sin\theta}.
\]
Write \(\eta=2\sin\theta/\sqrt r\) and
\(\I=\{1,3,\ldots,r-2\}\). Our Jones variable is \(q^2=A^4\).
We use the framed, unreduced colored Jones evaluation
\(\JF_{\mathbf n}(L;q^2)\) in the Kauffman bracket convention of
Section~\ref{sec:prelim}. For \(n\in\I\) the color on the skein is
\(n-1\), and a zero-framed unknot has value \([n]\).

Let \(M\) be a compact connected nonorientable \(3\)-manifold.
Write \(o_M\) for its orientation line bundle, \(D(o_M)\) for the
unit disk bundle and
\[
 X_M=\partial D(o_M),\qquad
 b_2(M)=\dim_{\F}H_2(M;\F),\qquad
 \epsilon(M)=
 \begin{cases}1&\partial M=\varnothing,\\0&\partial M\ne\varnothing.\end{cases}
\]
The total space of \(o_M\) is orientable. Fix its canonical orientation
and round the corners of the disk bundle. We write \(Z_r\) for the
oriented odd-level Reshetikhin--Turaev invariant with
\(Z_r(S^3)=\eta\). The scalar \(\kappa\) below is the factor
for a \(+1\) blow-up defined in \eqref{eq:surg}.

\Needspace{10\baselineskip}
\begin{theorem}\label{thm:general}
In the normalization of Section~\ref{sec:prelim},
\begin{equation}\label{eq:thicken}
 \TV_r(M;q)=2^{b_2(M)-\epsilon(M)}\eta^{-\chi(M)}Z_r(X_M).
\end{equation}
In particular, if the framed link \(L\subset S^3\) presents \(X_M\)
by integral surgery, with \(s\) components and linking matrix of
signature \(\sigma(L)\), then
\begin{equation}\label{eq:general}
 \TV_r(M;q)=2^{b_2(M)-\epsilon(M)}
 \eta^{1+s-\chi(M)}\kappa^{-\sigma(L)}
 \sum_{\mathbf n\in\I^s}
 \left(\prod_{j=1}^s[n_j]\right)\JF_{\mathbf n}(L;q^2).
\end{equation}
\end{theorem}

For closed \(M\), \(X_M\) is the orientation cover. If \(M\) has
boundary, then \(X_M\) also contains an interval bundle over
\(\partial M\). This distinction leads to a more useful version of
\eqref{eq:general} for cusped manifolds.

Suppose first that \(\partial M\) consists of a single Klein bottle.
Let \(E\) be the orientation cover. Its boundary is a torus with two
slopes \(\lambda,\mu\), the primitive negative and positive eigenlines
of the deck transformation. They meet once. Fill \(E\) with meridian
\(\mu\) and let \(K\) be the core in the resulting oriented
\(3\)-manifold \(Y\), framed by \(\lambda\). Write
\[
 \J_r(Y,K;n)=\frac{Z_r(Y,K_{n-1})}{\eta[n]}
 \quad(n\in\I),\qquad
 \J_r(Y,K;r-n)=\J_r(Y,K;n).
\]
The second equality defines the values on the complementary
representatives. The denominator uses the value of a colored unknot
in \(S^3\). The surgery formula in Section~\ref{sec:peripheral}
expresses every such coefficient in terms of framed colored Jones
polynomials in \(S^3\).

\begin{theorem}\label{thm:klein}
For a compact connected \(M\) with one Klein bottle as its entire
boundary,
\begin{equation}\label{eq:one}
 \TV_r(M;q)=2^{b_2(M)}\frac4r
 \sum_{n=1}^m\sin^2\!\left(\frac{\pi n}{r}\right)\J_r(Y,K;n).
\end{equation}
If \(Y=S^3\) and the framing is zero, then
\(\J_r(Y,K;n)=\JR_n(K;q^2)\), the reduced colored Jones polynomial
normalized to equal \(1\) on the unknot.
\end{theorem}

Theorem~\ref{thm:many} below treats any number of Klein bottle and
torus components, including the case of mixed boundary.
Corollary~\ref{cor:link} gives the corresponding multivariable
colored Jones formula. The weight in \eqref{eq:one} comes from
the state of the orientable interval bundle over a Klein bottle.

\subsection{Applications to volume}
Let \(\Lambda(t)=-\int_0^t\log|2\sin u|\,du\) be the Lobachevsky
function. Write \(v_3=3\Lambda(\pi/3)\) for the volume of the regular
ideal tetrahedron and
\(\Cat=\sum_{j\ge0}(-1)^j/(2j+1)^2=2\Lambda(\pi/4)\) for Catalan's
constant.

\begin{theorem}\label{thm:vol}
As \(r\) tends to infinity through the odd integers,
\begin{align}
 \TV_r(G;q)&=\sqrt{\frac{r}{2\sqrt3}}\,
      e^{rv_3/(2\pi)}\bigl(1+O(r^{-1})\bigr),\label{eq:G}\\
 \TV_r(\N;q)&=\sqrt{\frac r8}\,
      e^{r\Cat/\pi}\bigl(1+O(r^{-1})\bigr).\label{eq:N}
\end{align}
Both invariants are eventually positive. For \(M=G,\N\) one has
\[
 \lim_{\substack{r\to\infty\\ r\ {\rm odd}}}
 \frac{2\pi}{r}\log\TV_r(M;e^{2\pi\ii/r})=\Vol(M).
\]
\end{theorem}

We obtain the two Jones evaluations from the same family of
orientation-reversing surface bundles. The first is the ordinary
figure-eight knot evaluation. The second uses surgery coefficients
\(2,-2\) on the Borromean rings. We adapt the method of
\cite[\S7]{CZ}. For each color \(n=m-a\) near \(m\) we estimate
the inner sum uniformly in \(u=(a+1/2)/r\). We then
estimate the contribution of the remaining colors and perform the
outer sum. Here the linear pairing retains the sign \((-1)^a\)
and introduces a cotangent with a pole at the limiting endpoint.
The alternating sum in Lemma~\ref{lem:endpoint} accounts for both
features. For \(G\), a second maximum of the absolute values
requires a separate cancellation estimate.

Section~\ref{sec:prelim} fixes the normalizations.
Sections~\ref{sec:thicken} and~\ref{sec:peripheral} prove the general
formulas. Section~\ref{sec:examples} specializes them to the two
triangulations in \cite[\S3.4]{CY}. Section~\ref{sec:asym} gives the
asymptotic analysis.

\medskip
\Needspace{4\baselineskip}
\textbf{AI disclosure.} The authors used AI as an assistant tool in the development
of the paper (especially for the part of searching a relation between the Turaev-Viro invariants of nonorientable 3-manifolds and colored Jones polynomials generalizing the result of \cite{DKY}). The major proof strategy of volume conjectures of Turaev-Viro invariants follows paper of \cite{WA, CZ}

\section{State sums and framed links}\label{sec:prelim}

\subsection{The state sum}
We follow the conventions of the first author and Yang
\cite[Definitions~2.1 and~2.5]{CY}, with integer labels twice their
spins. Boundary components are coned to marked ideal vertices.
Only ordinary interior vertices contribute a vertex normalization.
For a spherical boundary component we extend this convention by
keeping the cone point marked as ideal. Counting that point as
an ordinary vertex would multiply the answer by \(\eta^2/2\).
A coloring takes values
in \(\{0,\ldots,r-2\}\). The three labels on a face must satisfy
the triangle inequalities, have even sum, and sum to at most
\(2(r-2)\). Put \(d_i=(-1)^i[i+1]\) and \([a]!=\prod_{s=1}^a[s]\).
The empty product is \(1\).

Use the unnormalized trivalent vertices of the Kauffman bracket
\cite[Chapter~9]{KL}. For a coloring \(c\), let \(\Theta_f(c)\)
and \(\Tet_\Delta(c)\) denote the evaluations of the theta graph of
a face and the planar tetrahedral graph dual to a tetrahedron. For
instance, if \(t=(i+j+k)/2\), then
\[
 \Theta(i,j,k)=(-1)^t
 \frac{[t+1]![t-i]![t-j]![t-k]!}{[i]![j]![k]!}.
\]
For a triangulation with \(v\) ordinary vertices, the state sum is
\begin{equation}\label{eq:state}
 \TV_r(M;q)=\left(\frac{\eta^2}{2}\right)^v
   \sum_c
   \frac{\prod_e d_{c(e)}\,\prod_\Delta\Tet_\Delta(c)}
        {\prod_f\Theta_f(c)}.
\end{equation}
Indeed \(\sum_i d_i^2=2\eta^{-2}\).
The conversion from the symmetric \(6j\)-symbols to \eqref{eq:state}
is local \cite[\S2.2 and Appendix~A]{DKY}. To see the signs, let
\(t_f\) be half the sum of the three integer labels at \(f\).
The tetrahedral phases in \cite[Definition~2.1]{CY} multiply to
\(\ii^{-2\sum_f t_f}=\prod_f(-1)^{t_f}\), and each triangular
square root occurs twice. These are the face signs and the
factorial quotients in the bracket formula. The argument counts
incidences with multiplicity and uses no orientation.

\begin{lemma}\label{lem:parity}
If the triangulation is ideal, let \(\TV'_r\) be the sum
\eqref{eq:state} restricted to even labels. Then
\(\TV_r(M;q)=2^{b_2(M)}\TV'_r(M;q)\).
\end{lemma}
\begin{proof}
We spell out the argument of \cite[Theorem~2.9 and Appendix~A]{DKY}
because it also applies to nonorientable manifolds. On the dual
handle complex, declare a \(2\)-cell to have coefficient one over
\(\F\) when the corresponding edge is oddly colored.
Face parity says that this chain is a cycle. Conversely, any such
cycle acts on an even coloring by replacing \(i\) by \(r-2-i\)
on its support. In each tetrahedron the supported edges form the
empty set, the three edges incident to a vertex, or four edges
complementary to an opposite pair. These are precisely the local
reflections preserving admissibility and the weight in the
face-factor expression of \cite[Proposition~A.1 and Lemma~A.3]{DKY}.
Since \(r-2\) is odd, this prescription is bijective between
pairs of an even coloring and a cycle and all colorings.
There are no dual \(3\)-cells, so there are \(2^{b_2(M)}\) cycles.
\end{proof}

\subsection{The oriented theory}
We use the odd-level Kauffman bracket theory of
Blanchet, Habegger, Masbaum and Vogel \cite{BHMV} over \(\mathbb C\),
with integer weights and Lagrangians as in
Gilmer and Masbaum \cite[\S\S2 and~11]{GM}. We use weight zero
unless explicitly stated. In addition to \(Z_r(S^3)=\eta\) we have
\(Z_r(S^2\times S^1)=1\).
Let \(e_i\) be the closure of the \(i\)-th Jones--Wenzl projector
in a solid torus. Write \(\langle\,\cdot\,\rangle_L\) for cabling
a framed link \(L\subset S^3\) followed by bracket evaluation, with
empty link of value \(1\). Our framed convention for odd dimensions is
\[
 \JF_{\mathbf n}(L;q^2)=
 \langle e_{n_1-1},\ldots,e_{n_s-1}\rangle_L .
\]
A positive framing twist in dimension \(n\) multiplies this by
\((-1)^{n-1}A^{n^2-1}\). We retain all framing factors in
the surgery formulas.

Let \(\Omega=\sum_{n\in\I}[n]e_{n-1}\), so that an isolated
zero-framed \(\Omega\)-unknot evaluates to \(\eta^{-2}\).
For surgery on \(S\subset S^3\) with \(s\) components and a disjoint
colored framed link \(K\), the convention is
\begin{equation}\label{eq:surg}
 Z_r(S^3_S,K)=
 \eta^{1+s}\kappa^{-\sigma(S)}
 \langle\Omega,\ldots,\Omega,K\rangle_{S\cup K},
 \qquad \kappa=\eta\langle\Omega\rangle_{U_{+1}},
\end{equation}
where \(U_{+1}\) is the \(+1\)-framed unknot
\cite[Definition~2.1]{DKY}. We suppress colors already specified on
\(K\). The form of \eqref{eq:surg} with \(K\) empty will give
\eqref{eq:general}.

\subsection{A weight observation}
In gluing two weight-zero cobordisms along their entire boundary
\(\Sigma\), the weight is the negative of a Maslov index
\cite[\S2, equation~(1)]{GM}. The three Lagrangians in
\(H_1(\Sigma;\Q)\) are the rational kernels of the two inclusions
and the chosen boundary Lagrangian. If an anti-symplectic map
preserves all three, the index is zero. In fact, it carries the
symmetric form defining the Maslov index to its negative. The
index also vanishes if two Lagrangians coincide. We will use
simultaneous gluing along disconnected boundaries.

\section{The orientation line and the state sum}\label{sec:thicken}

For an orientable manifold with boundary, the product with an
interval gives the ordinary double on its boundary. This is the
geometric input in the chain-mail proof of the double formula
\cite{Rob,BP,DKY}. For a nonorientable \(M\) the same local
calculation can be made inside the boundary of the disk bundle of
\(o_M\). In particular we will not need an embedding of the
nonorientable \(3\)-dimensional handlebody in \(S^3\).

\subsection{Surgery on the thickened handles}
Assume first that \(\partial M\ne\varnothing\) and take a
triangulation all of whose vertices are ideal.
Take the dual handle decomposition, with \(h_0,h_1,h_2\) handles
corresponding respectively to tetrahedra, faces and edges.
Let \(H\) be the union of the \(0\)- and \(1\)-handles. Write
\[
 W=D(o_M),\qquad W_1=W|_H,\qquad Y_1=\partial W_1.
\]
The \(4\)-manifold \(W_1\) is an oriented \(1\)-handlebody. The
attaching annuli for the \(3\)-dimensional \(2\)-handles lie in
\(\partial H\subset Y_1\), at the zero section of the interval
bundle over \(\partial H\). Their cores form a framed link \(C\)
in \(Y_1\), with framings from the annuli.
Thickening each \(2\)-handle gives an ordinary \(4\)-dimensional
\(2\)-handle, since the line bundle is trivial over the contractible
handle and hence over its attaching annulus.
Its framing is given by the annulus direction and the normal line.
Consequently \(X_M\) is surgery on \(C\) with precisely these framings.

\begin{lemma}\label{lem:surgery}
With \(C(c)\) denoting the link colored by the even labels \(c(e)\),
\begin{equation}\label{eq:attach}
 Z_r(X_M)=\eta^{h_2}
 \sum_{c\ {\rm even}}\left(\prod_e d_{c(e)}\right)Z_r(Y_1,C(c)).
\end{equation}
Here the sum initially allows arbitrary even labels.
\end{lemma}
\begin{proof}
Remove invariant tubular neighborhoods of the components of \(C\).
Reflection in the line fibers gives an orientation-reversing
involution of the resulting exterior. On each boundary torus
it fixes the annular longitude and reverses the meridian. Thus on
the full boundary it preserves the homology kernel of the exterior,
the span of the meridians and the span of the framed longitudes.
Choose the meridians as boundary Lagrangian. Both the original
filling and the surgery filling have weight zero by the observation
in Section~\ref{sec:prelim}. In the torus space the surgery filling
is the original solid torus cabled by \(\eta\Omega\), by the
surgery axiom \cite[Lemma~11.1]{GM}. Expanding the \(h_2\) copies
of \(\eta\Omega\) proves \eqref{eq:attach}.
\end{proof}

\subsection{Fusion at a dual face}
The belt sphere of each thickened \(1\)-handle is an \(S^2\).
The lateral boundary of the original \(3\)-dimensional \(1\)-handle
meets it in an equatorial circle. Exactly three attaching bands cross this sphere,
along the equator with the surface framing. Their colors are the
three edge labels of the corresponding face, with multiplicities.

\begin{lemma}\label{lem:fuse}
If any face is inadmissible then \(Z_r(Y_1,C(c))=0\). Otherwise
\begin{equation}\label{eq:cut}
 Z_r(Y_1,C(c))=\eta^{h_0-h_1}
 \frac{\prod_{\Delta}\Tet_\Delta(c)}{\prod_f\Theta_f(c)}.
\end{equation}
\end{lemma}
\begin{proof}
In a belt sphere choose a disk containing an equatorial arc
through all three bands. Put an \(\Omega\)-colored circle on its
boundary with the sphere framing. The complementary disk in the
same sphere misses the link. Hence this circle is a split
zero-framed unknot, and its insertion with coefficient \(\eta^2\)
leaves the invariant unchanged.

Apply the even-label fusion rule \cite[Lemma~3.3]{DKY} inside the
product of the disk with a short interval. For an admissible triple
\((i,j,k)\) the encircled strands are replaced by two disjoint
planar trivalent caps with coefficient
\(\eta^{-2}/\Theta(i,j,k)\). For all other triples the result
is zero. The insertion cancels \(\eta^{-2}\). Equivalently, the
normalized loop projects onto the trivial channel, whose
unnormalized trivalent generator pairs with itself to give
\(\Theta(i,j,k)\). The identity is used inside a closed bracket
evaluation. One can choose a surgery diagram for the ambient
manifold away from the ball containing the local replacement.

It is important here that the two caps have the correct framings
at the two ends of a possibly twisted \(3\)-dimensional handle.
In product coordinates for the thickened handle, slide each cap
back along its own half of the equatorial cylinder to the
corresponding attaching ball. The three strips and the planar cap
move together. At a foot where the equator is reflected, the
normal to its spanning disk is also reversed, since the thickening
is oriented. In the unoriented bracket the planar matching is
carried to the matching with the reflected order. This can be
checked before gluing by expanding the projectors in planar
Temperley--Lieb diagrams. The projector is invariant under reversal
of strand order, by its defining annihilation relations and leading
coefficient. The matching joins \((i+j-k)/2\) strands between the
first two blocks and the corresponding numbers between the other
pairs. Reflection preserves these multiplicities and introduces
no crossing or twist. Thus the same factor \(1/\Theta_f(c)\)
applies at every face. This argument is a calculation with closed
framed links and does not require a choice of orientations on
trivalent vertices across a nonorientable surface.

After fusion the belt spheres miss the skein. Cut and cap them
with empty balls. Each \(0\)-handle now gives \(S^3\) containing
the planar tetrahedral network on its equatorial \(S^2\), of value
\(\eta\Tet_\Delta(c)\). Rejoining two capped ends contributes
\(\eta^{-1}\) by the one-dimensional empty sphere pairing. This
also holds for two ends of the same component, since self-joining
adds a connected summand \(S^2\times S^1\) of invariant \(1\).
There is no Maslov term on a sphere. Multiplication gives
\eqref{eq:cut}.
\end{proof}

\begin{proof}[Proof of Theorem~\ref{thm:general}]
For an ideal triangulation, Lemmas~\ref{lem:surgery}
and~\ref{lem:fuse} give
\[
 Z_r(X_M)=\eta^{h_0-h_1+h_2}\TV'_r(M;q)
         =\eta^{\chi(M)}2^{-b_2(M)}\TV_r(M;q)
\]
by Lemma~\ref{lem:parity}.

For completeness, take a triangulation with \(v\) ordinary
vertices and remove disjoint balls about them to obtain \(M_0\)
with all vertices ideal. For a closed manifold take \(v\ge1\).
The state sums differ by the normalization
\(\TV_r(M;q)=(\eta^2/2)^v\TV_r(M_0;q)\).
The homology sequence of the pair with \(\F\) coefficients gives
\[
 b_2(M_0)=b_2(M)+v-\epsilon(M),\qquad
 \chi(M_0)=\chi(M)+v.
\]
Indeed the image of the top-dimensional class has rank one
exactly in the closed case. Removing a ball from \(M\) removes
two lifted balls from the horizontal boundary of \(W\) and joins
their boundary spheres by \(S^2\times[-1,1]\). Since the orientation
cover is connected, this adds a summand \(S^2\times S^1\) to \(X_M\).
Hence \(Z_r(X_{M_0})=\eta^{-v}Z_r(X_M)\). Substitution proves
\eqref{eq:thicken} in full generality. Expanding \eqref{eq:surg}
on a surgery presentation of \(X_M\) gives \eqref{eq:general}.
\end{proof}

\section{The formula on the orientation cover}\label{sec:peripheral}

\subsection{Boundary markings}
Let \(M\) be connected and nonorientable, with \(b\) Klein bottle
and \(t\) torus boundary components and no others, where \(b+t>0\).
Its Euler characteristic is zero. The horizontal boundary
\(E=S(o_M)\) is the orientation cover, with deck map \(\tau\).
The decomposition into horizontal and vertical boundary gives
\begin{equation}\label{eq:vertical}
 X_M=E\ \cup_{\partial E}\ D(o_M|_{\partial M}).
\end{equation}
The vertical pieces over the tori are product cylinders pairing the
two lifts. Choose meridian and longitude slopes \((\mu,\lambda)\)
meeting once on one lift and transport them to the other by \(\tau\).

Over a Klein bottle the vertical piece is the orientable interval
bundle
\[
 N=\MT\bigl(S^1\times[-1,1],(z,s)\mapsto(\bar z,-s)\bigr),
\]
where \(\MT(S,\varphi)=(S\times[0,1])/((x,1)\sim(\varphi(x),0))\).
Its boundary is a single torus. Let \(\lambda\) be an end circle
of the annulus and let \(\mu\) be the orbit of \((1,1)\) over two
time intervals. These are the primitive \(-1\) and \(+1\)
eigenslopes of the deck map and have geometric intersection one.
All slopes here are unoriented.

Fill the \(b+2t\) boundary tori of \(E\) with meridians \(\mu\).
Call the result \(Y\) and its link of cores \(K\), with framings
specified by the longitudes \(\lambda\).
For \(\mathbf n\in\I^b,\ \mathbf a\in\I^t\), give the cores over
the Klein bottles colors \(n_i-1\) and the two cores of each torus
pair the same color \(a_j-1\). Write \(K(\mathbf n,\mathbf a)\)
for this coloring. Define
\[
 w_r(n)=\frac4r\sin^2(\pi n/r)\quad(n\in\Z),\qquad
 c_r(n)=\frac{w_r(n)}{\eta[n]}\quad(n\in\I).
\]

\begin{theorem}\label{thm:many}
With the markings just described,
\begin{equation}\label{eq:many}
 \TV_r(M;q)=2^{b_2(M)}
 \sum_{\mathbf n\in\I^b,\ \mathbf a\in\I^t}
 \left(\prod_{i=1}^b c_r(n_i)\right)
 Z_r\bigl(Y,K(\mathbf n,\mathbf a)\bigr).
\end{equation}
In particular, for any surgery presentation of the pair
\((Y,K)\) by a framed link \(S\cup K'\) in \(S^3\), with
\(s\) surgery components in \(S\), the last factor is
\begin{equation}\label{eq:relative}
 \eta^{1+s}\kappa^{-\sigma(S)}
 \sum_{\mathbf j\in\I^s}
 \left(\prod_{\nu=1}^s[j_\nu]\right)
 \JF_{\mathbf j,\mathbf n,\mathbf a,\mathbf a}(S\cup K';q^2).
\end{equation}
\end{theorem}

\subsection{The Klein bottle calculation}
Use the bilinear pairing between the state spaces of oppositely
oriented tori. On each torus take the Lagrangian \(\Q\lambda\).
For \(\alpha=\mu,\lambda\), let \(e_j^\alpha\) be the state of a
solid torus with meridian \(\alpha\), core color \(j-1\) and
framing given by the other slope. For \(j\in\I\) these states
form a basis \cite[Theorem~2.4(3)]{DKY}. Equal-slope bases are
dual by gluing to \(S^2\times S^1\) and taking the trace on a
two-point sphere. For opposite choices the gluing gives a
zero-framed Hopf link, so
\begin{equation}\label{eq:hopf}
 \langle e_j^\lambda,e_n^\mu\rangle=\eta[jn].
\end{equation}
Indeed the fundamental meridian acts on color \(n-1\) by
\(-q^n-q^{-n}\). The Chebyshev polynomial of index \(j-1\) at
this scalar equals \([jn]/[n]\) for odd \(j\). Closing the other
component gives \([n]\). All these pairings have weight zero
since the three Lagrangians take at most two values.

\begin{lemma}\label{lem:klein}
The state of the orientable interval bundle over the Klein bottle is
\[
 Z_r(N)=\sum_{j\in\I}e_j^\lambda
       =\sum_{n\in\I}c_r(n)e_n^\mu .
\]
\end{lemma}
\begin{proof}
Pair first with \(e_j^\lambda\). Capping the annulus by two
disks produces a sphere. The disks are exchanged, so their
suspension is one solid torus with the required meridian.
Identify the capped fiber with the unit sphere so that the two
marked points are the poles and the return map is
\(\rho(x,y,z)=(x,-y,-z)\). Choose small oriented arcs tangent to
the positive \(x\)-direction at both poles. The push-off then
follows the ray of argument zero in each cap, giving precisely
the double-time slope \(\mu\). The pairing is the trace of
\(\rho\) on the one-dimensional sphere space with both points
colored \(j-1\). There is no weight correction since the rational
kernel of \(N\) is \(\Q\lambda\) and \(H_1(S^2)=0\).

To determine the sign, span the arcs by the strip in the ball
oriented by \(ds\wedge dt\) and parametrized by
\[
 B(s,t)=\bigl(\sin t\sin(\pi s/2),\,\sin t\cos(\pi s/2),\,
               s\cos t\bigr),\qquad |s|\le1,\quad |t|\le\varepsilon.
\]
For small \(\varepsilon\) this is an embedded band about the
diameter. Only its ends lie on the sphere, since
\(\|B(s,t)\|^2=1-(1-s^2)\cos^2t\). The boundary tangents
\(\partial_t\) at \(s=1\) and \(-\partial_t\) at \(s=-1\)
both give the positive \(x\)-direction at the poles. The colored
band is nonzero, as it can be paired with a complementary band
to close to a zero-framed unknot. Since
\(\rho B(s,t)=B(-s,-t)\) and the projector is invariant under
the planar half-turn, this generator is fixed by the extension
over the ball \cite[Proposition~11.8]{GM}. Each trace is \(+1\).

For the other basis, \eqref{eq:hopf} gives the coefficient
\(\eta\sum_{j\in\I}[jn]\). Multiplying it by \(\eta[n]\) yields
\[
 \frac4r\sin(\theta n)\sum_{s=0}^{m-1}\sin((2s+1)\theta n)
   =\frac4r\sin^2(m\theta n)=w_r(n).
\]
This proves the second equality.
\end{proof}

\begin{proof}[Proof of Theorems~\ref{thm:many} and~\ref{thm:klein}]
The deck map acts anti-symplectically on \(H_1(\partial E;\Q)\).
It preserves the kernel of \(E\), the kernel of the vertical
boundary by fiber reflection, and the spans of the chosen
longitudes and meridians. Thus the full-boundary gluing
\eqref{eq:vertical} and the simultaneous meridional filling both
have weight zero. This argument allows the homology kernel of
\(E\) to couple different tori.

For each vertical cylinder the identity operator gives the sum
of the dual basis tensors \(e_a^\mu\otimes e_a^\mu\) in the
transported markings. Use Lemma~\ref{lem:klein} on the other
pieces. Pairing with the state of \(E\) and applying
\eqref{eq:thicken} gives \eqref{eq:many}. Expanding the surgery
colors in \eqref{eq:surg} proves \eqref{eq:relative}.

For \(b=1,\ t=0\), absorb \(\eta[n]\) into the normalization of
\(\J_r\). Each pair \(\{n,r-n\}\) has a unique odd representative
and a unique representative at most \(m\), which may coincide.
Changing representatives preserves \(w_r\). The torus relation
\(e_{n-1}=e_{r-n-1}\) in \cite[Theorem~2.4(3)]{DKY} also preserves
the corresponding unknot brackets, since
\((-1)^{n-1}[n]=(-1)^{r-n-1}[r-n]\). Gluing to a link exterior
preserves the equality of solid-torus states independently on
each component. Dividing by the equal unknot brackets preserves
it as well. Thus for a zero-framed
knot in \(S^3\) the normalized small representative is exactly
its reduced colored Jones evaluation. This proves \eqref{eq:one}.
\end{proof}

\subsection{A single sum over link colors}
For a framed link \(L\) in \(S^3\), write
\(\widehat J_{\boldsymbol\nu}(L;q^2)\) for its bracket with
projectors of indices \(\nu_i-1\), divided by
\(\prod_i d_{\nu_i-1}\). This is the reduced colored Jones
evaluation with all framing factors retained. Put
\(I_m=\{1,\ldots,m\}\).

\begin{corollary}\label{cor:link}
In the setting of Theorem~\ref{thm:many}, let \(L=S\cup K'\)
and \(d=s+b+2t\). Then
\begin{equation}\label{eq:link}
 \begin{aligned}
 \TV_r(M;q)
  &=2^{b_2(M)}\eta^{1-d}\kappa^{-\sigma(S)}
    \sum_{\substack{\mathbf j\in I_m^s,\ \mathbf n\in I_m^b\\
                    \mathbf a\in I_m^t}}
     \widehat J_{\mathbf j,\mathbf n,\mathbf a,\mathbf a}(L;q^2)\\[-2pt]
  &\hspace{12mm}{}\times
     \prod_{\nu=1}^s w_r(2j_\nu)
     \prod_{i=1}^b w_r(n_i)
     \prod_{k=1}^t w_r(2a_k).
 \end{aligned}
\end{equation}
When \(Y=S^3\) one can take \(S=\varnothing\), so that \(L\) is
the link of filling cores. Each Klein bottle contributes the weight
\(4\sin^2(\pi n/r)/r\) and each torus contributes
\(4\sin^2(2\pi a/r)/r\) with the color \(a\) repeated on its two lifts.
\end{corollary}
\begin{proof}
Insert \eqref{eq:relative} into \eqref{eq:many} and divide out
the unknot evaluations. For odd representatives the factors are
\([j]^2\) on a surgery component, \(c_r(n)[n]=w_r(n)/\eta\)
on a Klein bottle core and \([a]^2\) on a torus pair.
Use \(\eta^2[j]^2=w_r(2j)\) and then the componentwise
reflection proved above. The weights are invariant under reflection.
\end{proof}

\section{Two applications of the colored Jones formula}\label{sec:examples}

\subsection{A family of punctured torus bundles}
Let \(P\) be a torus with an open disk removed. Take oriented
curves \(u,v\) meeting once and a reflection \(R\) interchanging
them. For example, interchange the coordinates of the square
torus and remove a small invariant disk centered at a fixed point
away from the curves. On the boundary collar \(R\) acts by
complex conjugation in the circle coordinate. Choose the positive
Dehn twist \(T_u\) supported off the collar, with upper off-diagonal
entry \(1\) in the basis \((u,v)\). For \(p\ge1\), put
\[
 f_p=T_u^pR,\qquad M_p=\MT(P,f_p).
\]
The boundary is a Klein bottle. The monodromy and its square satisfy
\begin{equation}\label{eq:mon}
 (f_p)_*=\begin{pmatrix}p&1\\1&0\end{pmatrix},\qquad
 f_p^2=T_u^p T_v^{-p}.
\end{equation}
The second equality holds relative to the boundary because
\(RT_uR=T_v^{-1}\). Thus the orientation cover is
\(E_p=\MT(P,T_u^pT_v^{-p})\), with page boundary \(\lambda\) and
open book meridian \(\mu\). A traversal of the book parameter is
the double-time trajectory of the reflection-fixed point on the
collar in \(M_p\). There is no extra boundary twist. Write
\((Y_p,K_p)\) for the filling and framed binding in
Theorem~\ref{thm:klein}. By the Wang sequence over \(\F\),
\[
 H_2(M_p;\F)\cong\ker((f_p)_*-1:H_1(P;\F)\longrightarrow H_1(P;\F)).
\]
In particular \(\delta_p=2^{b_2(M_p)}\) is \(1\) for odd \(p\)
and \(2\) for even \(p\).

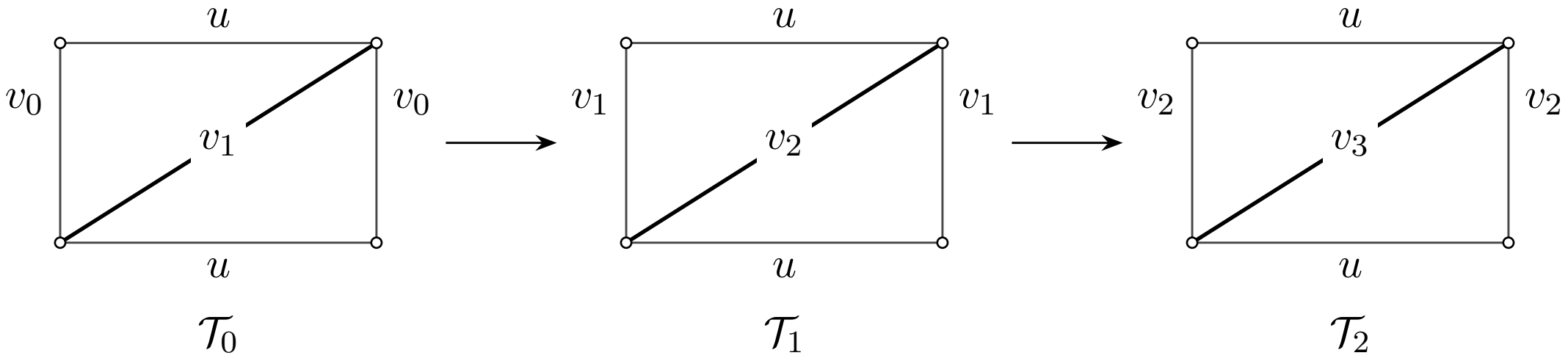
\begin{figure}[ht]
\centering
\begin{tikzpicture}[x=1cm,y=1cm,>=Stealth,
 edge/.style={line width=.55pt,draw=black!72},
 diag/.style={line width=1pt},every node/.style={font=\small}]
\foreach \a/\i/\j in {0/0/1,5.1/1/2,10.2/2/3}{
 \begin{scope}[shift={(\a,0)}]
 \draw[edge] (0,0) rectangle (2.85,1.8);
 \draw[diag] (0,0)--(2.85,1.8);
 \foreach \x in {0,2.85}\foreach \y in {0,1.8}
 \draw[fill=white,line width=.5pt] (\x,\y) circle (.047);
 \node[above] at (1.425,1.8) {\(u\)};
 \node[below] at (1.425,0) {\(u\)};
 \node[left] at (0,1.27) {\(v_{\i}\)};
 \node[right] at (2.85,1.27) {\(v_{\i}\)};
 \node[fill=white,inner sep=2pt] at (1.425,.9) {\(v_{\j}\)};
 \node at (1.425,-.83) {\(\mathcal T_{\i}\)};
 \end{scope}}
\foreach \x in {3.975,9.075}
  \draw[->,line width=.55pt] (\x-.5,.9)--(\x+.5,.9);
\end{tikzpicture}
\caption{The first two layers. Each parallelogram has been redrawn
as a rectangle in its own basis \((u,v_j)\). The old side \(v_j\)
is flipped and \(v_{j+1}\) becomes the side of the next rectangle.}
\label{fig:layers}
\end{figure}

\begin{lemma}\label{lem:models}
In the normalization of Section~\ref{sec:prelim},
\[
 \TV_r(G;q)=\TV_r(M_1;q)\qquad\text{and}\qquad
 \TV_r(\N;q)=\TV_r(M_2;q).
\]
\end{lemma}
\begin{proof}
Set \(v_j=ju+v\) and take the ideal triangulations
\(\mathcal T_j=\{u,v_j,v_{j+1}\}\) for \(0\le j\le p\).
For \(0\le j<p\) the flip from \(\mathcal T_j\) to
\(\mathcal T_{j+1}\) replaces \(v_j\) by \(v_{j+2}\)
(Figure~\ref{fig:layers}).
Layer one tetrahedron per flip and identify the initial triangulation
with \(\mathcal T_p=f_p(\mathcal T_0)\) by \(f_p\).
We give details of the layering construction \cite{Gue} to justify
its use with orientation-reversing monodromy.

On the punctured torus take straight arcs based at the puncture
and the linear representative \(f\) of \((f_p)_*\), using the
identification of the extended mapping class group of the
once-punctured torus with \(\mathrm{GL}_2(\Z)\). Extend the
sequence by \(\mathcal T_{i+p}=f\mathcal T_i\) for all \(i\in\Z\).
Let \(C_i\) be the union of the two arcs unchanged by the \(i\)-th
flip. Set \(d=3p\). Any \(d\) consecutive sets \(C_i\) have empty
intersection. Indeed, arcs in successive sets belong to a common
triangulation, so if they meet away from the puncture they agree.
An arc persisting for \(3p\) flips would belong to all four
triangulations \(f^j\mathcal T_i\), \(0\le j\le3\). Its four
inverse images would have distinct slopes in \(\mathcal T_i\),
which has only three. Here we used that the matrix in \eqref{eq:mon}
has eigenvalues of distinct absolute values and irrational eigenlines.

Choose continuous functions \(\omega_i\ge0\) vanishing precisely
on \(C_i\), with \(\omega_{i+p}(fx)=\omega_i(x)\). Put
\(W_b=\sum_{j=b}^{b+d-1}\omega_j>0\). Realize the triangulated
pages as graphs of heights
\[
 t_i=i+\sum_{a=1}^{d-1}
        \frac{\sum_{j=i-a}^{i-1}\omega_j}{W_{i-a}},
 \qquad
 t_{i+1}-t_i=\omega_i\sum_{a=0}^{d-1}\frac{1}{W_{i-a}}.
\]
The second identity follows by subtracting consecutive sums.
Thus consecutive pages meet exactly on \(C_i\). Cutting along
these arcs gives the quadrilateral of the flip. Between the graphs,
the vertical intervals over its sides collapse pointwise, giving
an ideal tetrahedron with the old diagonal on the bottom and the
new one on the top. The bounds \(i\le t_i\le i+d-1\) show that
the layers fill the product. Since \(t_{i+p}(fx)=t_i(x)+p\),
the quotient gives the required bundle up to reversal of time.
Passing to the puncture forgets the boundary parametrization.
For the compact model we use the marking fixed by \eqref{eq:mon}.

In each layer the opposite edge pairs are
\((v_j,v_{j+2})\), \((u,u)\), and \((v_{j+1},v_{j+1})\).
The end identification sends \((u,v_0,v_1)\) to
\((v_p,u,v_{p+1})\). For \(p=1\) this gives a single class,
and for \(p=2\) the two classes are
\(\{u,v_0,v_2\}\) and \(\{v_1,v_3\}\).
Thus each of the two tetrahedra in the latter case has one
opposite pair of the second class, and its other four edges
belong to the first. These are exactly the incidences in
\cite[\S\S3.4.1--3.4.2]{CY}. Only the state sums need to agree
here, so no identification of marked covers is required. Write
\(S(a,b)\) for the symbol with both rows equal to \((a,b,b)\).
Summing over spins with admissible faces gives, respectively,
\begin{equation}\label{eq:twoCY}
 \sum_a d_{2a} S(a,a),\qquad
 \sum_{a,b}d_{2a}d_{2b} S(a,b)^2.\qedhere
\end{equation}
\end{proof}

\subsection{The Gieseking manifold}\label{sub:G}
For \(p=1\), the open book with monodromy \(T_uT_v^{-1}\) is
the plumbing of a positive and a negative Hopf band
\cite[Definition~2.16, Theorem~2.17 and Exercise~2.23]{Etn}.
Its ambient manifold is \(S^3\), and the boundary of the plumbed
surface is the figure-eight knot \(4_1\), as is also seen from
the Seifert surface of the braid closure
\((\sigma_1\sigma_2^{-1})^2\). Its page longitude gives the
zero framing. Taking \((s,b,t)=(0,1,0)\) in \eqref{eq:link}
and applying Lemma~\ref{lem:models} gives
\begin{equation}\label{eq:fig8}
 \TV_r(G;q)=\sum_{n=1}^m w_r(n)\JR_n(4_1;q^2).
\end{equation}
The Habiro--L\^e formula
\cite[Theorem~5.1 and the following example]{Mas} reads
\begin{equation}\label{eq:habiro}
 \JR_n(4_1;q^2)=\sum_{k=0}^{m-1}P_{n,k},\qquad
 P_{n,k}=P_k(q^{2n}),\qquad
 P_k(z)=\prod_{j=1}^k(z+z^{-1}-q^{2j}-q^{-2j}).
\end{equation}
In fact the \(j\)-th factor of \(P_{n,k}\) is
\((q^{n-j}-q^{-n+j})(q^{n+j}-q^{-n-j})\), so
\(P_{n,k}=0\) for \(1\le n\le k\).

The geometric volume is \(v_3\). The six edges of the single ideal
tetrahedron form one class and the regular shape gives angle sum
\(2\pi\). Congruent equilateral horospherical triangles match
on all faces and give a complete cusp.

\subsection{The Borromean surgery description}\label{sub:borro}
To apply the same formula for \(p=2\) we need the marked filling
in \eqref{eq:one}. We give the description for the whole family.

\begin{lemma}\label{lem:borro}
The pair \((Y_p,K_p)\) is obtained by integer surgeries \(p,-p\)
on two components of the Borromean rings \(B\), with the remaining
component as the zero-framed binding. The two coefficients may
be interchanged by reversing conventions for positive twists.
\end{lemma}
\begin{proof}
Plumb two annular open books with identity monodromy along
rectangular neighborhoods of spanning arcs. This gives the
identity open book on \(P\). In each summand \(S^2\times S^1\)
the pages are \(\alpha_t\times S^1\), where the \(\alpha_t\)
are meridian arcs from the north to the south pole. The two balls
removed in the plumbing thicken the rectangles over complementary
half-intervals of page time
\cite[Definition~2.16 and proof of Theorem~2.17]{Etn}.
In each summand choose \(x\) in the interior of an arc at a time
in the untouched half-interval. The circles \(\{x\}\times S^1\)
then lie on distinct pages as the annular cores \(u,v\).

Remove a small product neighborhood of each circle before plumbing.
The exterior in its summand is \(D^2\times S^1\). The meridian
of the removed circle is \(m_0=\partial D^2\times\{s_0\}\), and
its page longitude is \(\ell_0=\{\mathrm{pt}\}\times S^1\), as
seen by moving \(x\) along the arc. Filling along \(m_0\) restores
the original summand. Filling instead along \(\ell_0\) gives
\(S^3\) with core an unknot \(U\) of meridian \(\ell_0\) and
preferred longitude \(m_0\).

Both replacements are disjoint from the plumbing balls. On a
page at the common endpoint of the two time intervals, the two
annuli become untwisted bands attached to alternating sides of
the plumbing square in opposite balls. Each \(U\) is isotopic
to \(\partial D^2\times\{s_0\}\) with \(s_0\) outside the
rectangle. Its disk meets the corresponding band in one spanning
arc. Thus the two unknots are the belt circles of the two bands,
and the boundary runs through them in order
\(u,v,u^{-1},v^{-1}\). This is the standard Borromean diagram
of the torus attaching circle with its two belt circles
\cite{GS}. The plumbed page lies in the common exterior, so its
boundary has the zero framing in \(S^3\) and the page framing
after either filling.

Changing the surgery coefficient on \(U\) from \(0\) to \(s\)
therefore changes the meridian of the dual filling from \(m_0\)
to \(m_0\pm s\ell_0\), with the same sign convention in the two
oriented product charts. Cutting at the
page and regluing by \(s\) twists along the curve has just this
effect on the boundary of a transverse meridional disk
\cite[proof of Theorem~5.7]{Etn}. Hence opposite coefficients
give \(T_u^p T_v^{-p}\), up to order and orientation. The two
orders are conjugate relative to the boundary.
\end{proof}

The surgery matrix is \(\operatorname{diag}(p,-p)\). Thus
\(H_1(Y_p;\Z)\cong(\Z/p\Z)^2\), which explains why for \(p=2\)
we keep two surgery components in \eqref{eq:link}.
For \(j,l,n\in\I\), let \(\JR_{j,l,n}(B;q^2)\) be the bracket
of the zero-framed Borromean rings divided by the three unknot
brackets. Use the reflected dimensions in \(1,\ldots,m\)
interchangeably in the reduced evaluation, as justified in the
proof of Theorem~\ref{thm:klein}. Put
\[
 \tau_j=(-1)^{j-1}A^{j^2-1},\qquad
 \mathcal B_{p,n}=\J_r(Y_p,K_p;n).
\]
Since the signature vanishes, \eqref{eq:relative} gives
\begin{equation}\label{eq:borroJ}
 \mathcal B_{p,n}=\eta^2
 \sum_{j,l\in\I}[j]^2[l]^2\tau_j^p\tau_l^{-p}
                   \JR_{j,l,n}(B;q^2).
\end{equation}
One dimension factor per filled component comes from the Kirby
color and one from the unreduced link bracket. The remaining
factor \(\eta[n]\) has been divided out. The result is unchanged
by exchanging the two surgery components or taking the mirror,
as also follows from the real symmetric expansion below.
Combining \eqref{eq:one} and \eqref{eq:borroJ} gives precisely
\eqref{eq:link} for \((s,b,t)=(2,1,0)\), with parity factor
\(\delta_p\).

\subsection{The manifold \texorpdfstring{\(\N\)}{N21}}\label{sub:N}
Define
\[
 D_k=\prod_{s=0}^k |1+q^{2s+1}|^2
    =\prod_{s=0}^k4\cos^2\!\left(\frac{\pi(2s+1)}r\right).
\]

\begin{proposition}\label{prop:two}
For \(1\le n\le m\), \(\mathcal B_{2,n}
=\sum_{k=0}^{m-1}P_{n,k}/D_k\). In particular,
\begin{equation}\label{eq:borroTV}
 \TV_r(\N;q)=2\sum_{n=1}^m w_r(n)
             \sum_{k=0}^{m-1}\frac{P_{n,k}}{D_k}.
\end{equation}
\end{proposition}
\begin{proof}
Use Habiro's expansion \cite{Hab} in the sine-factor form given
immediately after (4.1) in \cite[\S4.2]{DKY}. Dividing by the
three unknot evaluations gives
\[
 \JR_{j,l,n}(B;q^2)=
 \sum_{k=0}^{m-1} B_k P_{j,k}P_{l,k}P_{n,k},\qquad
 B_k=(2\sin\theta)^2
 \left(\prod_{s=k+1}^{2k+1}2\sin(\theta s)\right)^{-2}.
\]
Indeed, writing \(s_j=2\sin(\theta j)\), the sine block after
division by its central factor is
\(\prod_{a=1}^k s_{n-a}s_{n+a}=(-1)^kP_{n,k}\).
The three unknot dimensions contribute \(s_j s_l s_n/s_1^3\)
in the Jones convention of \cite{DKY}, canceling the central
factors and leaving \(s_1^2\) from the prefactor \(1/s_1\).
The bracket signs also cancel on dividing by the three bracket
dimensions, since all framings and pairwise linking numbers vanish.
The signs from the
three blocks cancel the sign \((-1)^k\) in Habiro's sum.
Use the small representatives before specialization, so that
all nonzero summands have factorial arguments below \(r\).
The factors \(\tau_j^2=q^{j^2-1}\) and \([j]^2\) are preserved
by \(j\mapsto r-j\). Consequently \eqref{eq:borroJ} becomes
\begin{equation}\label{eq:Ak}
 \mathcal B_{2,n}=\eta^{-2}\sum_{k=0}^{m-1}B_k|A_k|^2P_{n,k},
 \qquad A_k=\frac4r\sum_{j=1}^m
             \sin^2(\theta j)q^{j^2-1}P_{j,k}.
\end{equation}

Put \(L=2k+1\) and use the Gaussian binomial
\(\qbin{L}{\ell}_Q=\prod_{j=1}^\ell(1-Q^{L+1-j})/(1-Q^j)\).
The finite \(q\)-binomial theorem gives
\begin{align}
 (z-1)z^kP_k(z)
 &=\prod_{s=-k}^k(z-q^{2s})\notag\\
 &=\sum_{\ell=0}^L(-1)^\ell q^{-\ell(L-\ell)}
      \qbin{L}{\ell}_{q^2}z^{L-\ell}.\label{eq:qbin}
\end{align}
By reflection \(A_k\) is \(1/(2r)\) times the sum over \(j\bmod r\)
of \(q^{j^2-1}(2-z-z^{-1})P_k(z)\) at \(z=q^{2j}\).
Multiply \eqref{eq:qbin} by \(-(z-1)z^{-k-1}\).
Each monomial \(z^a\) sums against \(q^{j^2}\) to
\(\mathfrak g\,q^{-a^2}\), where
\(\mathfrak g=\sum_{j\bmod r}q^{j^2}\).
The two terms from \(z-1\) contribute equally after reflecting
\(\ell\mapsto L-\ell\) in the second. Since
\(-\ell(L-\ell)-(k+1-\ell)^2=-(k+1)^2+\ell\), we get
\[
 A_k=-\frac{\mathfrak g}{r}q^{-1-(k+1)^2}H_L(-q;q^2),
 \qquad H_L(z;Q)=\sum_{\ell=0}^L\qbin{L}{\ell}_Q z^\ell.
\]
The change \((j,t)\mapsto(j-t,j+t)\) is bijective modulo odd
\(r\), so \(|\mathfrak g|^2=r\). Comparing coefficients gives
\[
 H_{L+1}=(1+z)H_L-z(1-Q^L)H_{L-1}.
\]
Induction starting with \(1,1+z\) gives
\(H_L(v;v^2)=\prod_{j=1}^L(1+v^j)\).
Taking \(v=-q\) and using
\[
 \prod_{s=k+1}^{2k+1}|1-q^{2s}|^2
 =\prod_{s=1}^{2k+1}|1+q^s|^2
    \prod_{j=0}^k|1-q^{2j+1}|^2
\]
shows that \(B_k|A_k|^2=\eta^2/D_k\).
Equation~\eqref{eq:Ak} proves the first assertion. Now use
Theorem~\ref{thm:klein}, with \(\delta_2=2\), and
Lemma~\ref{lem:models}.
\end{proof}

We can also read the geometric volume from the triangulation in
\cite[\S3.4.2]{CY}. Give each tetrahedron dihedral angle
\(\pi/2\) on the opposite pair of the first spin in \(S(a,b)\),
and \(\pi/4\) on the other four edges. Both edge sums are \(2\pi\).
Choose horospheres so that the right isosceles triangles at all
corners have equal leg lengths. A face pairing preserves the
distinguished edge and hence the segment lengths on the face.
Thus the horocycles match, with no dilation around an edge,
and the cusp sections are compact and flat. This gives the
complete structure. Each tetrahedron has volume
\(\Lambda(\pi/2)+2\Lambda(\pi/4)=\Cat\), so \(\Vol(\N)=2\Cat\).

\section{Uniform asymptotics and the sum over colors}\label{sec:asym}

\subsection{The color parameter}
The calculation in \cite[\S7]{CZ} consists of an asymptotic
expansion with a color parameter, a bound for the other colors,
and a final Laplace estimate for the color sum. We follow these
steps with a different last estimate. In \cite[Eq.~(7.73)]{CZ}
the summands are squared moduli. Our formula \eqref{eq:one} pairs
the colored evaluations linearly. We therefore keep track of their
signs throughout. We derive the estimates below directly from
the products in Section~\ref{sec:examples}. In particular we use
no hypothesis on Whitehead link filling slopes.

Write \(T_0=\TV_r(G;q)\), \(T_1=\TV_r(\N;q)\), and let \(h=0,1\).
For \(0\le a\le m-1\) put
\[
 n=m-a,\qquad u=u_a=\frac{a+1/2}{r}=\frac12-\frac nr,
 \qquad t=t_k=\frac{k+1/2}{r}.
\]
Thus \(2u\) is the parameter \(x\) of \cite[Eq.~(7.6)]{CZ}, with
\(N=m\). Define the weighted color evaluations
\[
 W_{h,a}=\sum_{k=0}^{n-1}U_h(a,k),\qquad
 U_h(a,k)=\frac{2\sin(2\pi n/r)}{\sqrt r}\,
                         \frac{P_{n,k}}{D_k^h}.
\]
By \eqref{eq:fig8}, \eqref{eq:habiro} and \eqref{eq:borroTV},
\begin{equation}\label{eq:pairing}
 T_h=\frac{2^h}{\sqrt r}\sum_{a=0}^{m-1}\cot(\pi u_a)\,W_{h,a}.
\end{equation}
Indeed \(2\sin(2\pi n/r)\cot(\pi u)=4\sin^2(\pi n/r)\).
The half-step in \(u\) keeps the sum away from the pole but
makes its first few weights of order \(r\).

Let \(Q_j=\prod_{s=1}^j |2\sin(2\pi s/r)|\), with \(Q_0=1\).
The two sine products in \eqref{eq:habiro} give the exact formula
\begin{equation}\label{eq:term}
 U_h(a,k)=\frac{(-1)^{\min(a,k)}}{\sqrt r\,D_k^h}
                         \frac{Q_{n+k}}{Q_{n-k-1}} .
\end{equation}
In fact, the \(j\)-th factor of \(P_{n,k}\) is
\(-4\sin(2\pi(n-j)/r)\sin(2\pi(n+j)/r)\).
For \(j\le k<n\) the first sine is positive and the second is
positive exactly for \(j\le a\). The central factor of the
quotient of products is supplied by the sine in \(U_h\).

\subsection{The rate and its maxima}
Put
\[
 \begin{aligned}
 g(s)&=\log|2\sin(2\pi s)|,& F(t)&=\int_0^t g(s)\,ds,\\
 c(s)&=\log|2\cos(2\pi s)|,& H(t)&=\int_0^t c(s)\,ds.
 \end{aligned}
\]
The functions \(F,H\) are continuous, odd and \(1/2\)-periodic,
with \(H(t)=F(t+1/4)\). On the triangle
\(\mathcal D=\{(u,t):u,t\ge0,\ u+t\le1/2\}\) define
\begin{equation}\label{eq:phase}
 \Phi_h(u,t)=F(t+u)+F(t-u)-2hH(t).
\end{equation}

\begin{lemma}\label{lem:max}
Uniformly over the indices in \eqref{eq:term},
\(\log|U_h(a,k)|=r\Phi_h(u,t)+O(\log r)\).
The maxima of \(\Phi_h\) on \(\mathcal D\) are as follows.
\[
 \begin{array}{cccc}
 \toprule
 h & \rho_h=\max\Phi_h & (0,t_h^*) & \text{other maxima}\\
 \midrule
 0 & v_3/(2\pi) & (0,5/12) & (1/4,1/6)\\
 1 & \Cat/\pi   & (0,3/8) & \text{none}\\
 \bottomrule
 \end{array}
\]
\end{lemma}
\begin{proof}
Endpoint and midpoint Riemann sums give
\[
 \log Q_j=rF(j/r)+O(\log r),\qquad
 \log D_k=2rH(t_k)+O(\log r).
\]
Here \(0\le j<r\), \(0\le k<m\). Each sample is at least
\(1/(4r)\) from the singular set of its logarithm since \(r\)
is odd. On the bounded number of mesh intervals within \(1/r\)
of that set both sample values and integral averages are
\(O(\log r)\). On the rest the error is bounded by the total
variation, also \(O(\log r)\). Shifting an endpoint by at most
\(1/r\) has the same cost. Apply this to \eqref{eq:term} and use
\(F(1/2-s)=-F(s)\) to obtain \eqref{eq:phase}.

For fixed \(t\) the derivative
\(\partial_u\Phi_h=g(t+u)-g(t-u)\) has the sign of
\(\sin(4\pi t)\sin(4\pi u)\), by subtracting the two squared
sines. Monotonicity extends across isolated singularities by
continuity. Thus for \(0<t<1/4\) the maximizing color parameter
is \(u=1/4\), and for \(1/4<t<1/2\) it is \(u=0\). The resulting
values, extended to the endpoints, are
\begin{equation}\label{eq:slices}
 \max_{0\le u\le 1/2-t}\Phi_h(u,t)=
 \begin{cases}
 2(1-h)H(t),&0\le t\le 1/4,\\
 2F(t)-2hH(t),&1/4\le t\le 1/2.
 \end{cases}
\end{equation}
For \(h=0\) the two branches attain their maxima at \(1/6\)
and \(5/12\), respectively. They have the same value since
\[
 2H(1/6)=2F(5/12)=\Lambda(\pi/6)/\pi=v_3/(2\pi)
\]
by the duplication identity for \(\Lambda\).
For \(h=1\) the first branch vanishes and the derivative of the
second is \(2\log|\tan(2\pi t)|\). The maximum is at \(3/8\),
with value
\[
 \frac1\pi\int_0^{3\pi/4}\log|\tan s|\,ds
 =-\frac1\pi\int_0^{\pi/4}\log(\tan s)\,ds=\Cat/\pi .
\]
The last equality follows by substituting \(x=\tan s\) and
integrating the geometric expansion of \(1/(1+x^2)\).
\end{proof}

\subsection{The saddle for a prescribed color}
For small \(u\), let \(t=Y_h(u)\) be the critical point of
\(t\mapsto\Phi_h(u,t)\) near \(t_h^*\). Its equation is
\[
 4\bigl(\sin^2(2\pi t)-\sin^2(2\pi u)\bigr)
      =\bigl(4\cos^2(2\pi t)\bigr)^h .
\]
For each \(h\), the branch near \(t_h^*\) is determined by
\begin{equation}\label{eq:branches}
 \sin^2(2\pi Y_0(u))=\tfrac14+\sin^2(2\pi u),\qquad
 \sin^2(2\pi Y_1(u))=\tfrac12(1+\sin^2(2\pi u)).
\end{equation}
Both branches are even and analytic near zero. Put
\[
 \varphi_h(u)=\Phi_h(u,Y_h(u)),\;
 \beta_h(u)=-\partial_t^2\Phi_h(u,Y_h(u)),\;
 \mathcal A_h(u)=\frac{2}{(4|\cos(2\pi Y_h(u))|)^h}
                         \sqrt{\frac{2\pi}{\beta_h(u)}} .
\]
As \(\partial_u\partial_t\Phi_h(0,t_h^*)=0\), we have
\(\varphi_h''(0)=2g'(t_h^*)\) and
\(\beta_h(0)=-2g'(t_h^*)+2hc'(t_h^*)\). In particular,
\begin{equation}\label{eq:table}
 \begin{array}{cccc}
 \toprule
 h&\beta_h(0)&-\varphi_h''(0)& \mathcal A_h(0)\\
 \midrule
 0&4\pi\sqrt3&4\pi\sqrt3&\sqrt{2/\sqrt3}\\
 1&8\pi&4\pi&1/(2\sqrt2)\\
 \bottomrule
 \end{array}
\end{equation}
There are constants \(\epsilon,b>0\) such that for \(|u|\le\epsilon\)
one has \(\beta_h(u)\ge b\) and
\(\varphi_h(u)\le\rho_h-bu^2\). For \(0\le u\le\epsilon\)
this critical point is the unique global maximum in its slice.
Indeed at \(u=0\) there is a strict gap outside a small interval
about \(t_h^*\), by Lemma~\ref{lem:max}. The gap persists by
compactness after decreasing \(\epsilon\), and the phase is
strictly concave in that interval.

\begin{proposition}\label{prop:fixed}
For \(0<u_a\le\epsilon\) one has uniformly
\begin{equation}\label{eq:uniform}
 W_{h,a}=(-1)^a e^{r\varphi_h(u_a)}
 \left(\mathcal A_h(u_a)+\frac{\mathcal A_{h,1}(u_a)}r+O(r^{-3/2})\right),
\end{equation}
where \(\mathcal A_{h,1}\) is a smooth even function on
\([-\epsilon,\epsilon]\).
\end{proposition}
\begin{proof}
Choose a fixed interval about \(t_h^*\) contained in \((1/4,1/2)\).
We may shrink it and \(\epsilon\) so that throughout this
rectangle \(u<t\), \(u+t<1/2\), and
\(\partial_t^2\Phi_h\le-b/2\). The terms outside the interval
are exponentially small relative to \(e^{r\varphi_h(u)}\) by
the slice gap and Lemma~\ref{lem:max}. Inside, \(k>a\) and
the entire sign is \((-1)^a\).

Set \(z_\pm=1/2-t\pm u\). Both lie in a compact subinterval of
\((0,1/2)\). Since \(Q_j Q_{r-1-j}=r\) by the product over all
nontrivial \(r\)-th roots of unity, \eqref{eq:term} gives
\[
 (-1)^a U_h(a,k)=
 \frac{\sqrt r\,D_k^{-h}}{Q_{rz_+-1/2}\,Q_{rz_--1/2}} .
\]
We use the uniform expansions
\begin{align}
 \log Q_{rz-1/2}
   &=rF(z)+\tfrac12\log(r/2)-\frac{g'(z)}{24r}
      +O(r^{-2}),\label{eq:qmid}\\
 \log D_k^{-1}
   &=-2rH(t)-c(t)-\log 2-\frac{c'(t)}{6r}
      +O(r^{-2}).\label{eq:dmid}
\end{align}
In \eqref{eq:qmid}, \(rz-1/2\) is an integer. To prove it,
separate \(g(s)=\log(4\pi s)+g_0(s)\), where \(g_0\) is smooth
and \(g_0(0)=g_0'(0)=0\). The singular part sums to
\((rz-1/2)\log(4\pi/r)+\log\Gamma(rz+1/2)\).
Stirling's formula gives the integral of that part times \(r\),
plus \(\tfrac12\log(r/2)-1/(24rz)+O(r^{-2})\).
Euler--Maclaurin summation for \(g_0\) gives
\(r\int_0^z g_0(s)\,ds-g_0'(z)/(24r)+O(r^{-2})\).

For \eqref{eq:dmid} use \(D_{m-1}=\prod_{j=1}^{r-1}(1+q^j)=1\),
since the odd representatives meet each pair of residues modulo
negation once. Hence \(\log D_k^{-1}=2\sum_{s=k+1}^{m-1}c(t_s)\).
The nodes from \(t_k=t\) to \(t_m=1/2\) are equally spaced.
Apply the trapezoidal Euler--Maclaurin formula on this smooth
interval, omitting both endpoints and using \(H(1/2)=c'(1/2)=0\).

Consequently, with \(b_h(t)=2(4|\cos(2\pi t)|)^{-h}\) and
\(C_h(u,t)=(g'(z_+)+g'(z_-))/24-h c'(t)/6\), we have
\begin{equation}\label{eq:local}
 (-1)^a U_h(a,k)=r^{-1/2}e^{r\Phi_h(u,t)}b_h(t)
        \left(1+\frac{C_h(u,t)}r+O(r^{-2})\right).
\end{equation}
The correction is smooth and even in \(u\).

For clarity, set \(\xi=\sqrt r\,(t-Y_h(u))\). Strict concavity
makes the part with \(|\xi|>r^{1/20}\) smaller than every power of
\(r^{-1}\) after removing \(e^{r\varphi_h(u)}\). In the remaining
window, expand the phase through degree four and the amplitude
through degree two. After removing \(r^{-1/2}e^{r\varphi_h(u)}\)
the result is
\[
 e^{-\beta_h(u)\xi^2/2}
 \left(b_h(Y_h(u))+r^{-1/2}P_1(u,\xi)+r^{-1}P_2(u,\xi)
             +O\bigl(r^{-3/2}(1+|\xi|^9)\bigr)\right).
\]
Here \(P_1\) is odd and \(P_2\) is even in \(\xi\), with
coefficients smooth and even in \(u\). The bound follows from
Taylor's theorem since \(r^{-1/2}|\xi|^3=o(1)\) on this window.
Poisson summation replaces each polynomial times a Gaussian
on the shifted lattice of mesh \(r^{-1/2}\), with its mesh factor,
by its integral with an exponentially small error. This is uniform
in the shift and in \(u\), since \(\beta_h\) stays in a compact
subinterval of \((0,\infty)\). The odd term integrates to zero.
The constant term gives \(\mathcal A_h\), and the integral of \(P_2\)
against the Gaussian defines \(\mathcal A_{h,1}\). This proves
\eqref{eq:uniform}.
\end{proof}

\subsection{Colors away from the endpoint}
For \(G\), the second maximum in Lemma~\ref{lem:max} occurs at
\(u=1/4\). Near this point the color ratio \(2n/r=1-2u\) is close
to \(1/2\), a case studied by Wong and Au \cite{WA} for the
figure-eight knot. To obtain the analogue of
\cite[Proposition~7.10]{CZ}, we estimate the cancellation near
this maximum by taking two finite differences in \(k\).

\begin{lemma}\label{lem:far}
For every fixed sufficiently small \(\delta>0\),
\[
 \frac{2^h}{\sqrt r}\sum_{u_a\ge\delta}\cot(\pi u_a)\,W_{h,a}
                   =O(r^{-1}e^{r\rho_h}).
\]
For \(h=1\) the right side can be replaced by
\(O(e^{r(\rho_1-\gamma)})\) for some \(\gamma>0\).
\end{lemma}
\begin{proof}
By Lemma~\ref{lem:max}, outside fixed neighborhoods of the
maxima there is an exponential gap, which absorbs the polynomial
loss in the logarithmic estimate and the number of terms. Since
the cotangent is bounded for \(u\ge\delta\), it remains to handle
a small square about \(p_*=(1/4,1/6)\) for \(h=0\).

Write \(d=|(u,t)-p_*|\). Here \(k<a\), so the sign of \(U_0\)
is \((-1)^k\). The phase has zero gradient and Hessian
\(-4\pi\sqrt3\,\mathrm{Id}\) at \(p_*\). Both numerator and
denominator of \eqref{eq:term} have the form in \eqref{eq:qmid}
with arguments \(1/2-u+t\) and \(1/2-u-t\) in compact subintervals
of \((0,1/2)\). In particular for some \(b_*>0\),
\[
 |U_0(a,k)|\le C r^{-1/2}e^{r\rho_0-b_*rd^2}.
\]
For fixed \(a\) denote the shift \(k\mapsto k+1\) by a superscript
\(+\). With \(U=U_0(a,k)\), the exact ratio is
\[
 U^+=-R U,\qquad
 R=4\sin\!\left(\frac{2\pi(n-k-1)}r\right)
     \sin\!\left(\frac{2\pi(n+k+1)}r\right).
\]
It is smooth in \(u,t,1/r\), with limiting value \(1\) at \(p_*\).
Consequently \(|1-R|\le C(d+r^{-1})\) and \(|R^+-R|\le C/r\).
In the sum over the square replace \(U\) by
\[
 \tfrac14(U+2U^++U^{++})
     =\tfrac14\bigl((1-R)^2+R(R^+-R)\bigr)U .
\]
The change is exponentially small on the scale \(e^{r\rho_0}\),
since only strips at the outer edges of the square are affected
and the weight depends only on \(a\). The resulting contribution
to \eqref{eq:pairing} is bounded by
\[
 \frac{C e^{r\rho_0}}r
 \sum_{a,k}(d^2+r^{-1})e^{-b_*rd^2}=O(r^{-1}e^{r\rho_0}),
\]
using the zeroth and second moments of a two-dimensional Gaussian
on a mesh of size \(1/r\).
\end{proof}

\subsection{The alternating sum at the endpoint}
The positive Laplace integral in \cite[Eqs.~(7.78)--(7.82)]{CZ}
is replaced here by the following half-integer sum. The constant
\(\pi/2\) can also be seen in
\(\sum_{a\ge0}(-1)^a/(a+1/2)=\pi/2\). The estimate below justifies
its use with an amplitude that varies with \(r\).

\begin{lemma}\label{lem:endpoint}
Let \(f\) be smooth, even and compactly supported in
\((-\epsilon,\epsilon)\). Suppose \(\psi\) is smooth and even
there, \(\psi(0)=0\) and \(\psi(u)\le-bu^2\) with \(b>0\).
Then for every fixed \(L>0\),
\begin{equation}\label{eq:alt}
 \sum_{a\ge0}\frac{(-1)^a}{a+1/2}f(u_a)e^{r\psi(u_a)}
                  =\frac\pi2 f(0)+O_L(r^{-L}),
 \qquad u_a=\frac{a+1/2}{r}.
\end{equation}
The summands are understood to vanish outside the support of \(f\).
\end{lemma}
\begin{proof}
Put \(G_r(s)=f(s/r)e^{r\psi(s/r)}\), extended by zero, and use
\(\widehat G_r(\xi)=\int_{\R}G_r(s)e^{-\ii s\xi}\,ds\).
For each integer \(j\ge0\),
\[
 \|G_r^{(j)}\|_{L^1(\R)}=O_j(r^{(1-j)/2}).
\]
Indeed, after setting \(s=\sqrt r\,v\), the first derivative
of \(r\psi(v/\sqrt r)\) is \(O(|v|)\) since \(\psi'(0)=0\),
and all higher derivatives are bounded on the rescaled support.
Each derivative in \(v\) of \(G_r(\sqrt r\,v)\) is bounded by a
polynomial in \(|v|\) times \(e^{-bv^2}\).

By evenness, the left side of \eqref{eq:alt} equals
\begin{align*}
 \frac12\sum_{s\in\Z+1/2}G_r(s)\frac{\sin(\pi s)}{s}
 &=\frac14\int_{-\pi}^{\pi}
            \sum_{s\in\Z+1/2}G_r(s)e^{\ii s\xi}\,d\xi\\
 &=\frac14\sum_{\nu\in\Z}(-1)^\nu
       \int_{2\pi\nu-\pi}^{2\pi\nu+\pi}\widehat G_r(\xi)\,d\xi ,
\end{align*}
by Poisson summation. Integration by parts \(j>1\) times gives
\(\int_{|\xi|\ge\pi}|\widehat G_r(\xi)|\,d\xi
=O_j(r^{(1-j)/2})\). Hence replacing the last line by
\(\tfrac14\int_{\R}\widehat G_r(\xi)\,d\xi\) incurs the stated
error upon choosing \(j\) sufficiently large. Fourier inversion
gives \(\pi G_r(0)/2\).
\end{proof}

\begin{proof}[Proof of Theorem~\ref{thm:vol}]
Choose an even smooth cutoff \(\chi\) supported in
\((-\epsilon,\epsilon)\) and equal to one on
\([-\epsilon/2,\epsilon/2]\). In \eqref{eq:pairing} we may
insert \(\chi(u_a)\) at a cost \(O(r^{-1}e^{r\rho_h})\) by
Lemma~\ref{lem:far} and the strict gap in the transition region.
Use Proposition~\ref{prop:fixed} and set
\[
 \psi(u)=\varphi_h(u)-\rho_h,\qquad
 f_j(u)=\chi(u)\,\pi u\cot(\pi u)\, \mathcal A_{h,j}(u)
 \quad (j=0,1),\qquad \mathcal A_{h,0}=\mathcal A_h .
\]
The factor \(\pi u\cot(\pi u)\) is even and extends smoothly
with value \(1\) at zero. We obtain
\[
 \frac{T_h}{\sqrt r\,e^{r\rho_h}}
 =\frac{2^h}{\pi}\sum_{a\ge0}
      \frac{(-1)^a e^{r\psi(u_a)}}{a+1/2}
         \left(f_0(u_a)+\frac{f_1(u_a)}r\right)
     +O(r^{-3/2}\log r).
\]
The logarithm bounds the absolute sum of the remainders against
\(1/(a+1/2)\). This is why we kept the smooth correction in
\eqref{eq:uniform}. A uniform relative error \(O(r^{-1})\)
alone would lose a logarithm in this step.

Applying Lemma~\ref{lem:endpoint} to both amplitudes gives
\[
 T_h=2^{h-1} \mathcal A_h(0)\sqrt r\,e^{r\rho_h}(1+O(r^{-1})).
\]
Now \eqref{eq:table} gives the coefficients
\(1/\sqrt{2\sqrt3}\) and \(1/\sqrt8\), respectively, and
Lemma~\ref{lem:max} gives the two exponential rates.
This proves \eqref{eq:G} and \eqref{eq:N}. The leading terms
are positive and the sums are real, so the logarithms are
defined for all sufficiently large odd \(r\). The volume
computations in Sections~\ref{sub:G} and~\ref{sub:N} complete
the proof.
\end{proof}

\raggedbottom
\Needspace{27\baselineskip}
\subsection*{Finite-level checks}
As a check on the framing and the parity factor, we compared
the two state sums in \eqref{eq:twoCY} with the corresponding
colored sums in \eqref{eq:fig8}--\eqref{eq:habiro} and
\eqref{eq:borroTV} in the field
\(\Q[X]/(\Phi_r(X))\), where \(\Phi_r\) denotes the \(r\)-th
cyclotomic polynomial and \(q\) is represented by \(X\).
For each odd \(r\) from \(3\) through \(39\) both differences
vanished exactly. For \(1\le p\le6\) and odd \(3\le r\le13\)
we also compared the layered state sum of \(M_p\) with two forms
of the surgery sum, namely \eqref{eq:borroJ} inserted in
\eqref{eq:one} and the small-color formula \eqref{eq:link}.
At \(100\) decimal digits of working precision, the largest
absolute discrepancy divided by \(\max(1,|\TV_r|)\) was less
than \(4\cdot10^{-94}\).

For Table~\ref{tab:check} we evaluated \eqref{eq:pairing} using
\eqref{eq:term} and checked each value against the original
colored products. The same scaled discrepancy was below \(10^{-80}\).
The table uses
\(V_r(M)=(2\pi/r)\log\TV_r(M;q)\) and the leading terms
\(L_r(M)\) of \eqref{eq:G} and \eqref{eq:N}. To compare
with the tables in \cite[\S3.4]{CY}, multiply \(V_r(M)\) by
\(r/(r-2)\).
\begin{table}[ht]
\centering
\caption{Scaled logarithms and ratios to the leading terms.}
\label{tab:check}
\small
\begin{tabular}{@{}r@{\qquad}rr@{\qquad}rr@{}}
\toprule
 &\multicolumn{2}{c}{Gieseking manifold}&\multicolumn{2}{c}{\(\N\)}\\
\cmidrule(r){2-3}\cmidrule(l){4-5}
\(r\) & \(V_r(G)\) & \(\TV_r(G;q)/L_r(G)\)
 & \(V_r(\N)\) & \(\TV_r(\N;q)/L_r(\N)\)\\
\midrule
31 &1.24430603&1.03652314&1.97606513&1.03443531\\
101&1.12054999&1.01134807&1.91144837&1.01042536\\
201&1.07858669&1.00560538&1.88248245&1.00522391\\
401&1.05221040&1.00278657&1.86264001&1.00261492\\
601&1.04191355&1.00185423&1.85452681&1.00174396\\
\bottomrule
\end{tabular}
\end{table}

\end{document}